\documentclass[a4paper,12pt]{amsart}
\usepackage{graphicx}
\usepackage{amssymb}
\usepackage{enumitem}
\usepackage[sort&compress, numbers] {natbib}
\usepackage{mathtools}
\graphicspath{ {./images/} }
\usepackage[font=small,labelfont=bf]{caption}
\usepackage{subcaption}
\usepackage{booktabs}    
\usepackage{siunitx}     
\usepackage{longtable}   
\usepackage{csquotes}

\DeclareMathOperator{\Arg}{Arg}
\newcommand{\Uconds}{\textup{(U1)}--\textup{(U5)}}

\theoremstyle{plain} 
\newtheorem{theorem}{Theorem}[section]
\newtheorem*{theorem*}{Theorem}
\newtheorem{proposition}[theorem]{Proposition}
\newtheorem*{proposition*}{Proposition}
\newtheorem{lemma}[theorem]{Lemma}
\newtheorem*{lemma*}{Lemma}
\newtheorem{corollary}[theorem]{Corollary}
\newtheorem*{corollary*}{Corollary}

\theoremstyle{definition} 
\newtheorem{definition}[theorem]{Definition}
\newtheorem*{definition*}{Definition}

\newtheorem*{example*}{Example}

\theoremstyle{remark} 

\newtheorem*{remark*}{Remark}

\newcounter{minutes}
\divide\time by 60
\newcounter{hours}
\multiply\time by 60 \addtocounter{minutes}{-\time}

\begin{document}
\title{M\"{o}bius symmetries and uniqueness of harmonic extensions of step functions} 


\author{Jie Huang}
\address{Jie Huang, School of Mathematical Sciences, Huaqiao University, Quanzhou, Fujian 362021,  P. R. China.}
	\email{jie.huang@hqu.edu.cn}

\author{Antti Rasila}
\address{Antti Rasila, Mathematics with Computer Science Program, Guangdong Technion, 241 Daxue Road, Jinping District, Shantou, Guangdong 515063, People's Republic of China and Department of Mathematics, Technion -- Israel Institute of Technology, Haifa 32000, Israel.}
\email{antti.rasila@iki.fi; antti.rasila@gtiit.edu.cn}

\author{Terry Wallace}
\address{Terry Wallace, Office of Academic Success, University of Tennessee Health Sciences, 920 Madison Ave., Memphis, Tennessee 38163, United States of America}
\email{wallaceterrywayne@gmail.com}


\begin{abstract}
We study harmonic extensions of step functions, whose dilatations are finite Blaschke products, and investigate M\"{o}bius symmetries of their dilatations. More precisely, we show that when such a dilatation $B$ admits a non-identity M\"{o}bius transformation $\mu$ such that $B \circ \mu = B$, this symmetry imposes a coset structure on a particular family of harmonic extensions of step functions that share the dilatation $B$. We use this structure to prove uniqueness results for the harmonic extension of a step function among its coset. We also show that when $B$ does not admit such a symmetry, members of the family of functions can only fail to be unique on a measure-zero set of configurations or a semi-algebraic set of possible image polygons.
\end{abstract}

\maketitle

\section{Introduction}

One of the most celebrated results of classical complex analysis is the Riemann mapping theorem, which says that, for any simply connected domain $\Omega \subsetneq \mathbb{C}$, there exists a conformal mapping $f:\mathbb{D} \to \Omega$ where $\mathbb{D}$ is the unit disk, and $f$ is unique up to the normalizations $f(0) = w_0\in \Omega$, and $f'(0) = 1$. For harmonic mappings, it is natural to consider generalizations of the Riemann mapping theorem for sense-preserving univalent harmonic mappings $f:\mathbb{D} \to \Omega$, satisfying normalizations $f(0) = 0$ and $f_z(0) = 1$. Such a mapping $f$ admits a representation $f = h + \overline{g}$ with a given analytic dilatation $a(z) = g’/h'$, where $h$ and $g$ are analytic functions.

The study of univalent harmonic mappings as generalizations of conformal mappings was first systematically explored by Clunie and Sheil-Small in \citep{ClunieSheilSmall1984}. In particular, they established the concept of the analytic dilatation $a(z)$ of a harmonic mapping $f$ as an organizational invariant for harmonic mappings. Their work, along with the work of Hengartner and Schober in \citep{HengartnerSchober1987}, established the field of study into univalent harmonic mappings. Sheil-Small would later establish the fundamental facts about our object of study, the harmonic extension of a step function, in \citep{SheilSmall1989} using this framework. Sheil-Small would show here that the Poisson integral of a step function has an analytic dilatation that is a finite Blaschke product of degree $n$ and maps $\mathbb{D}$ onto a polygon with $n+2$ sides at most. The decompositions and group invariances of finite Blaschke products, as studied in the work of Craighead-Carroll and Cassier-Chalendar in \citep{CraigheadCarroll1995} and \citep{CassierChalendar2000}, respectively, are key to explaining the M\"{o}bius symmetry structure we investigate in this paper.

The generalization of the Riemann mapping theorem to univalent harmonic mappings with a given analytic dilatation was considered by Hengartner and Schober in \citep{HengartnerSchober1986}, where they established the existence of such a mapping \textit{into} a bounded, simply connected domain with a locally connected boundary. Sheil-Small's work in \citep{SheilSmall1989} establishes the existence of harmonic mappings onto polygons. The uniqueness question remains relatively open, with some relevant uniqueness results listed here. The work of Hengartner and Schober in \citep{HengartnerSchober1986} establishes uniqueness for the case where $a(z) = z$. The work of Weitsman in \citep{Weitsman2000} extends this to $a(z) = z^n$ for a harmonic mapping $f$ that maps onto a bounded convex domain. Bshouty, Lyzzaik, and Weitsman later extended this to dilatations $B(z)$, which are finite Blaschke products, and $f$ maps onto a bounded convex domain in \citep{BshoutyLyzzaikWeitsman2007}. The general uniqueness problem for finite Blaschke product dilatations remains open, although some work has been done.

In \citep{BHRW2026}, partial uniqueness results were obtained for $f: \mathbb{D} \to \Omega_{n+2}$ where $f$ is the harmonic extension of a step function whose dilatation is a finite Blaschke product $B_n$ of degree $n$, and $\Omega_{n+2}$ is a Jordan polygonal domain with $n+2$ vertices. In this setting, the dilatation $B_n$ and points $\Gamma = \lbrace \eta_1, \dots, \eta_{n+2} \rbrace \subset \mathbb{T}$ are prescribed. The set $\Gamma$ consists of the jump points of the step function $\hat{f}$ from $\mathbb{T}$ to the vertices of $\Omega_{n+2}$. These vertices are not prescribed, but determined from $B_n$ and $\Gamma$ by 
\begin{equation}\label{eqn:side vectors}
d_{\eta_k} = -i\tau \dfrac{\prod_{j=1}^{n}\left( 1 - \overline{p_j}\eta_k \right) \prod_{m = 1}^{n+2}\eta_m}{\prod_{m\neq k}\left(\eta_m - \eta_k \right)},
\end{equation}
given in \citep[Proposition 3.1]{BHRW2026} where $p_j$ are the roots of $B_n$. Then, $\hat{f}$ can be harmonically extended via the Poisson integral to obtain $f$, which is a sense-preserving harmonic mapping from $\mathbb{D}$ onto $\Omega_{n+2}$.

In \citep[Lemma 2.2]{BHRW2026}, it is shown that the $n-1$ nontrivial solutions to $B_n(z) = B_n(\eta_1)$ can be used to determine $n-1$ sets of points $\Lambda_j = \lbrace\lambda_{1,j}, \dots, \lambda_{n+2, j} \rbrace \subset \mathbb{T}, j = 1, \dots, n-1$. Each of these $\Lambda_j$ can be used with $B_n$ and equation \eqref{eqn:side vectors} to determine new step functions $\hat{F_j}$ which can also be harmonically extended to new functions $F_j$ onto new polygonal domains $\Omega_{j,n+2}$. In \citep[Corollary 2.4]{BHRW2026}, it is shown that, when investigating the uniqueness of $f$ with prescribed dilatation $B_n$, the functions $F_j$ are the only possible threats to the uniqueness of $f$. These functions $F_j$ can then be considered competitors to $f$ and their images $\Omega_{j,n+2}$ can be considered competing image polygons.

In this paper, we study this family of competitors to $f$ in more detail. We show that if $B_n$ admits a certain symmetry with a M\"{o}bius transformation $\mu$ such that $B_n \circ \mu = B_n$, it partitions $f$ and its competitors $F_j$ into cosets, and this coset structure is visible in the polygons onto which $f$ and $F_j$ map. Competitors within the same coset as $f$ are considered symmetric competitors, and competitors outside that coset are non-symmetric competitors to $f$. The main result, Theorem \ref{thm:degn c}, shows that the image polygons of these functions within the same coset are scaled and rotated copies of each other. This structure is used in Corollary \ref{cor:2Uniqueness} to provide a uniqueness result for $n=2$ and Corollary \ref{cor:WeitsmanExtension} to extend \citep[Theorem 3]{Weitsman2000} to non-convex polygonal domains. We then provide results showing that non-symmetric competitors can only threaten the uniqueness of $f$ \enquote{rarely} for specific choices of $\Gamma$ in Corollary \ref{cor:measure zero} and for specific image polygons $\Omega_{n+2}$ in Theorem \ref{thm:semi-algebraic polygons}.

We consider the uniqueness problem of the harmonic extension of a step function $\hat{f}: \mathbb{T} \to \lbrace v_1, \dots, v_{n+2}\rbrace$ on the complex plane, where $\mathbb{T}$ is the unit circle. It is known that $\hat{f}$ can be harmonically extended to a function $f: \mathbb{D} \to \Omega_{n+2}$, where $\Omega_{n+2}$ is the $(n+2)$-gon whose vertices are the points $\lbrace v_1, \dots, v_{n+2}\rbrace$. It is also known that the complex dilatation of $f$, $a(z) = g'(z)/h'(z)$, is a finite Blaschke product $B_n$ of degree at most $n$. Consider the following uniqueness conditions:

\begin{enumerate}[label=(U\arabic*), ref=(U\arabic*), itemsep=2pt]
\item \label{cond:jumppoints} The set $\Gamma = \lbrace\eta_1, \dots, \eta_{n+2}\rbrace$ is a set of ordered, cyclic, positively oriented, distinct points on $\mathbb{T}$;
\item \label{cond:vertices} The set $V = \lbrace v_1, \dots, v_{n+2}\rbrace$ is a set of ordered, cyclic, positively oriented, distinct points in $\mathbb{C}$ that form the ordered vertices of a polygon $\Omega_{n+2}$;  
\item \label{cond:function} The function $f$ is a sense-preserving univalent harmonic mapping from the unit disk $\mathbb{D}$ onto $\Omega_{n+2}$ whose dilatation is a finite Blaschke product $B_n$ with degree $n$; 
\item \label{cond:arcimages} $f((\eta_k, \eta_{k+1})) = v_k$ for $k = 1, \dots, n+2$ with $\eta_{n+3} = \eta_1$, and $(\eta_k, \eta_{k+1})$ is the arc along the unit circle between $\eta_k$ and $\eta_{k+1}$; 
\item \label{cond:normalizations} $f(0) = 0$, $f_z(0) = 1$. 
\end{enumerate}

\begin{definition}
A set of points satisfying \ref{cond:jumppoints} that maps onto the vertices of a Jordan polygon under the associated harmonic extension of a step function an \textit{admissible configuration} of jump points. 
\end{definition}
The uniqueness question is whether for $f$, given these uniqueness conditions \Uconds, there exist another admissible configuration of points $\Lambda = \lbrace\lambda_1, \dots, \lambda_{n+2}\rbrace$ such that, for another analogous function $F$, $F$ maps onto the same polygon $\Omega_{n+2}$.

From \citep[Corollary 2.4]{BHRW2026}, it is known that there are only $n-1$ possible functions for which the failure of uniqueness of $f$ could happen. Fixing an admissible configuration $\Gamma$ of $n+2$ points on $\mathbb{T}$ and Blaschke product $B_n$ of degree $n$, the only possible competing functions are given by the $n-1$ sets of admissible configurations $\Lambda_j$, $j = 1, \dots, n-1$ such that $\lambda_{j,k} = B_n^{-1}(B_n(\eta_k) \cdot e^{j2\pi i})$. That is, the only possible competing functions are those derived from the rotations of an integer multiple of $2\pi$ of $B_n(\Gamma)$ in the image of $\mathbb{T}$ under $B_n$.

\section{Group structure of competing functions}

Let $B_n$ be a Blaschke product of degree $n>1$. Then, we consider the set $G_{B_n}$ of continuous functions $\alpha: \mathbb{T} \to \mathbb{T}$ such that $B_n \circ \alpha = B_n$. By \citep[Theorem 3.1]{CassierChalendar2000}, $G_{B_n}$ is a cyclic group of order $n$. If we move from continuous functions on the unit circle to holomorphic functions on the unit disk, we may restate \citep[Theorem 3.1]{CraigheadCarroll1995}.

\begin{theorem}\cite[Theorem 3.1]{CraigheadCarroll1995}\label{thm:gamma structure}
Let $B_n$ be a finite Blaschke product of degree $n$. Let $\mu$ be a holomorphic function from the unit disk to the unit disk such that $B_n \circ \mu = B_n$, and let $\Gamma_{B_n}$ be the set of all such $\mu$. Then, 

\begin{enumerate}[itemsep=2pt]
\item The function \(\mu\) is M\"{o}bius; 
\item \(\Gamma_{B_n} = \lbrace\mathrm{id}, \mu, \mu^2, \dots, \mu^{k-1}\rbrace\) for some positive integer \(k\geq 2\); 
\item \(k\) divides \(n\); 
\item There exists a \(\gamma \in \mathbb{D}\) such that \(\mu(\gamma) = \gamma\).
\item \(B_n\) may be written as a composition \(B_n = B_{n/k} \circ B_{k}\) where \(B_k\) and \(B_{n/k}\) are finite Blaschke products with degree \(k\) for \(B_k\) and \(n/k\) for \(B_{n/k}\), and \(B_k\) may be taken to be
\[
B_k(z) = \left( \dfrac{z - \gamma}{1 - \overline{\gamma}z} \right)^{k}.
\]
\end{enumerate}
\end{theorem}

We note that $\Gamma_{B_n}$ is a group under the composition operator. Furthermore, $\Gamma_{B_n}$ is a subgroup of $G_{B_n}$, from the fact that the restriction of $\Gamma_{B_n}$ to $\mathbb{T}$ is a group homomorphism into $G_{B_n}$. Then, we know $\Gamma_{B_n}$ is a cyclic group of order $k$. Further discussion of groups of M\"{o}bius transformations can be found in \citep[Chapter 5]{Beardon1983}.

\begin{definition}
Let $f$ be the harmonic extension of a step function onto the $(n+2)$-gon $\Omega_{n+2}$ with degree $n$ Blaschke dilatation $B_n$ where $\lbrace\eta_1, \dots, \eta_{n+2}\rbrace \subset \mathbb{T}$ are the jump points of $f$. A competitor $F$ with jump points $\lbrace\lambda_k = \alpha(\eta_k)\rbrace$ for $\alpha \in G_{B_n}$ and all $k$ is a \textit{symmetric competitor} to $f$ if $\alpha \in \Gamma_{B_n}$. If $\alpha \notin \Gamma_{B_n}$, then $F$ is a \textit{non-symmetric competitor} to $f$. 
\end{definition}

We may describe the structure of the set of competitors to such an $f$ using the subgroup structure given by Lagrange's theorem.

\begin{proposition}\label{prop:lagrange}
Let $\alpha$ generate $G_{B_n}$ and identify the $n-1$ possible competitors to $f$ with the elements 
$\alpha, \alpha^2, \dots, \alpha^{n-1}$ of $G_{B_n}$, so that $F_j \leftrightarrow \alpha^j$. Then, the $k-1$ nontrivial symmetric competitors correspond to the non-identity elements of $\Gamma_{B_n}$, i.e., those $j$ that are multiples of $n/k$. The remaining $n-k$ competitors are divided into $n/k - 1$ cosets of $\Gamma_{B_n}$ in $G_{B_n}$ that are not $\Gamma_{B_n}$ itself, each of size $k$.
\end{proposition}

\begin{remark*}
Geometrically, we may regard the unit circle on the image side $B_n|_{\mathbb{T}}$ as having $n$ ordered layers, according to the increasing argument of the branch, so that when $z$ traverses the unit circle, the image point makes $n$ revolutions on the image side. If $B_n|_{\mathbb{T}}$ is considered as such an $n$-tuple curve over $\mathbb{T}$, then $\alpha$ rotates a point by $2\pi$. The symmetric competitors of $f$ are then exactly the rotations of $\lbrace B_n(\eta_1), \dots, B_n(\eta_{n+2})\rbrace$ by an integer multiple of $n/k$. 
\end{remark*}

We may characterize these finite Blaschke products admitting such a symmetry.

\begin{proposition}\label{prop:order k divides n}
Let $B_n$ be a finite Blaschke product of degree $n \geq 2$ with zeros $p_1, \dots, p_n$ with multiplicity, and let $k$ divide $n$. Then, the following are equivalent:

\begin{enumerate}[itemsep=2pt]
\item $k$ divides $\vert\Gamma_{B_n}\vert$. 
\item There exists a $\gamma \in \mathbb{D}$ and a Blaschke product $B_{n/k}$ of degree $n/k$ such that $B_n = B_{n/k} \circ \varphi_\gamma^k$ where
$$
\varphi_\gamma(z) = \dfrac{z - \gamma}{1 - \overline{\gamma}z}.
$$
\item There exists a $\gamma \in \mathbb{D}$ for which the zeros of $B_n$ form the vertices of $n/k$ pseudo-hyperbolic regular $k$-gons centered at $\gamma$, where each $k$-gon can potentially degenerate to a single point $\gamma$ with multiplicity $k$.
\item There exists a $\gamma \in \mathbb{D}$ where the $n-1$ critical points of $B_n$ in $\mathbb{D}$ partition into one point $\gamma$ with multiplicity $k-1$ and $n/k - 1$ pseudo-hyperbolic regular $k$-gons centered at $\gamma$, where each $k$-gon can potentially degenerate to $\gamma$ with multiplicity $k$. 
\end{enumerate}
\end{proposition}

\begin{proof}
To see (1) implies (2), let $\vert \Gamma_{B_n} \vert = k_0$ with $k_0 | n$. We know $\Gamma_{B_n}$ is cyclic of order $k_0$, and Theorem \ref{thm:gamma structure}(5) tells us $B_n = B_{n/k_{0}} \circ B_{k_0}$. Since $k | k_0$, 
$$
\varphi_\gamma^{k_0} = \left( \varphi_\gamma^{k} \right)^{k_0/k},
$$
and 
$$
B_n = \left( B_{n/k_0} \circ (\cdot)^{k_0/k} \right) \circ \varphi_\gamma^k.
$$
But then $\left( B_{n/k_0} \circ \left( \cdot \right)^{k_0/k} \right)$ is a Blaschke product of degree $n/k_0 \cdot k_0/k = n/k$. 

To see that (2) implies (1), let $\mu = \varphi_\gamma^{-1} \circ \left(\zeta \cdot \right) \circ \varphi_\gamma$, where $\left(\zeta \cdot\right)$ denotes multiplication by $\zeta = e^{2\pi i/k}$. Then,
\begin{eqnarray*}
B_n \circ \mu & =& B_{n/k} \circ \varphi_\gamma^k \circ \mu 
 = B_{n/k} \circ \left(\varphi_\gamma \circ \mu\right)^k \\
& = &B_{n/k} \circ \left( \zeta \cdot \varphi_\gamma \right)^k 
= B_{n/k} \circ \varphi_\gamma^k = B_n.
\end{eqnarray*}
Furthermore, $\mu^m$ is the identity iff $k$ divides $m$, so $\langle \mu \rangle \leq \Gamma_{B_n}$ has order $k$, $k$ divides $\vert \Gamma_{B_n} \vert$, and (1) is equivalent to (2). 

To see that (2) implies (3), we note that the roots of $B_n$ are exactly the solutions to $\varphi_\gamma^k(p_{m,j}) = B_{n/k}^{-1}(0) = q_m$ for $j = 0, \dots, k-1$ and $m = 1, \dots, n/k$. Solving, we see that the solutions lie at
$$
p_{m,j} = \dfrac{\zeta^jq_m^{1/k} + \gamma}{1 + \zeta^j\overline{\gamma}q_m^{1/k}}
$$
where $\zeta = e^{2\pi i/k}$. Then, this gives us a set of $n$ points partitioned into $n/k$ pseudo-hyperbolic regular $k$-gons centered at $\gamma$, with common radii $\vert q_m^{1/k} \vert$ and the common rotation factor $\zeta$. If any $q_m = 0$, then this forces the degenerate pseudo-hyperbolic $k$-gon with all $k$ vertices at $\gamma$. In the opposite direction, let $\varphi_\gamma(p_{m,j}) = q_m^{1/k}\cdot \zeta^j$. Note that $\varphi_\gamma^{-1}$ converts pseudo-hyperbolic rotations about $\gamma$ to Euclidean rotations about the origin. Then note that
$$
\prod_{j=0}^{k-1}\left(z - q_m^{1/k}\zeta^j\right) = z^k - q_m, \quad \text{ and }  \quad \prod_{j=0}^{k-1}\left( 1 - \overline{q_m^{1/k}\zeta^j}z\right) = 1 - \overline{q_m}z^k,
$$
and we obtain
\begin{align*}
B_n \circ \varphi_\gamma^{-1}(z) & = e^{i\theta}\prod_{m=1}^{n/k}\prod_{j = 0}^{k-1}\dfrac{z - q_m^{1/k}\zeta^j}{1 - \overline{q_m^{1/k}\zeta^j}z} \\
& = e^{i\theta}\prod_{m=1}^{n/k}\dfrac{z^k - q_m}{1 - \overline{q_m}z^k}. \\
\end{align*}
Then we define $B^*_{n/k}(z^k) = B_n \circ \varphi_\gamma^{-1}(z)$ so that
$$
B^*_{n/k}(z) := e^{i\theta}\prod_{m=1}^{n/k}\dfrac{z - q_m}{1 - \overline{q_m}z}
$$
and we obtain $B_n = B_n \circ \varphi_\gamma^{-1} \circ \varphi_\gamma = B^*_{n/k} \circ \varphi_\gamma^k$. This $B^*_{n/k}$ is the desired Blaschke product of degree $n/k$, which establishes (2). 

We next show that (2) and (4) are equivalent. In the forward direction, consider 
$$
B_n'(z) = B'_{n/k}(\varphi_\gamma^k(z))\cdot k\varphi_\gamma^{k-1}(z)\cdot \varphi'_\gamma(z).
$$
This function vanishes  where $\varphi_\gamma$ vanishes, $\gamma$, with multiplicity $k-1$.  This function also vanishes where $B'_{n/k}(\varphi_\gamma^k)$ vanishes. Assume $z \neq \gamma$. Then, $B_n'(z) = 0$ when $B'_{n/k} \circ \varphi_\gamma^k(c_{m,j}) = 0$, or  $\varphi_\gamma^k(c_{m,j}) = w_{m}$ for $m = 1, \dots, n/k-1$ where $\lbrace w_m \rbrace$ are the critical points of $B_{n/k}$. Solving, we obtain, for integers $m$ and $j$ with $1\leq m\leq n/k-1$ and $0\leq j\leq k-1$, the partial set of critical points of $B_n$,
$$
c_{m,j} = \dfrac{\zeta^jw_m^{1/k} + \gamma}{1 + \overline{\gamma}\zeta^jw_m^{1/k}}.
$$
As with the roots, this is a collection of $n/k - 1$ pseudo-hyperbolic $k$-gons. Together with the critical point at $\gamma$ with multiplicity $k-1$, we obtain $k\cdot(n/k-1) + k - 1 = n - 1$ total critical points of $B_n$ with multiplicity accounted for. Then, there can be no other critical points of $B_n$ in $\mathbb{D}$ outside of these. 

To show (4) implies (2), consider the set $C$ of critical points of $B_n$ as the union of the point $\gamma$ with multiplicity $k-1$ and the $n-k$ vertices of $n/k - 1$ pseudo-hyperbolic regular $k$-gons. We wish to show that there exists a $B_{n/k}^*$ of degree $n/k$ and $\gamma$ such that $B_n = B_{n/k}^* \circ \varphi_\gamma^k$. Take the critical subset of the vertices of the $n/k - 1$ pseudo-hyperbolic regular $k$-gons and push forward by $\varphi_\gamma^{k}$. For each $k$-gon centered at $\gamma$, this push-forward sends those $k$ critical points to single points $w_m := (r_m e^{i\theta_m})^k$ for some $r_m < 1$, $m = 1, \dots n/k - 1$. This yields a set of $n/k - 1$ points to be the critical set of our desired $B_{n/k}^*$. By the result of \citep[Theorem 29.1]{Heins1962} as given in \citep[Theorem A]{KrausRoth2008}, such a $B_{n/k}^*$ exists. Then, we consider $B_n^* := B_{n/k}^* \circ \varphi_\gamma^k$. This $B_n^*$ has degree $n/k \cdot k = n$, and by the result of the forward direction in the paragraph above, its critical set is exactly the union of $\gamma$ with multiplicity $k-1$  and the collection of vertices of  $n/k - 1$ pseudo-hyperbolic $k$-gons centered at $\gamma$. Then $B_n$ and $B_n^*$ are both finite Blaschke products of degree $n$ with identical critical sets. By the result of \citep{Nehari1947} as given in \citep[Theorem A]{KrausRoth2008}, a finite Blaschke product is uniquely determined by its set of critical points up to postcomposition with a disk automorphism, so $B_n = \psi \circ B_n^*$, where $\psi$ is a disk automorphism. Take $B_n = \left(\psi \circ B_{n/k}^* \right)\circ \varphi_\gamma^k$ where $\psi \circ B_{n/k}^*$ is the desired Blaschke product of degree $n/k$. Then (2) and (4) are equivalent. 
\end{proof}

\begin{remark*}
The case for $n = 2$, where $B_2$ has roots at $p_1$ and $p_2$ in $\mathbb{D}$, may be seen as a degenerate case of the above proposition, where there is only a single critical point in $\mathbb{D}$, and the roots lie on a line with pseudo-hyperbolic midpoint 
$$
\gamma = \dfrac{p_1\left(1 - \vert p_2\vert^2\right) + p_2\left(1 - \vert p_1\vert^2\right)}{1 - \vert p_1p_2\vert^2}
$$ 
which we may consider a pseudo-hyperbolic $2$-gon. 
\end{remark*}

For convenience, we also state Proposition \ref{prop:order k divides n} for the case where $n = k$ along with an additional equivalent condition (5) on the competitors to $f$ having such a finite Blaschke product as a dilatation. 

\begin{proposition}[$n = k$]\label{prop:order n}
Assume that $f$ satisfies the uniqueness conditions \Uconds{} with dilatation $B_n$, a finite Blaschke product of degree $n \geq 2$. Then, the following are equivalent:

\begin{enumerate}[itemsep=2pt]
\item $\vert\Gamma_{B_n}\vert = n$. 
\item There exists a $\gamma \in \mathbb{D}$ and a degree-one Blaschke product $B_1$ with $B_n = B_1 \circ \varphi_\gamma^n$ where
\begin{equation*}
    \varphi_\gamma(z) = \dfrac{z - \gamma}{1 - \overline{\gamma}z}.
\end{equation*}
\item There exists a $\gamma \in \mathbb{D}$ for which the zeros of $B_n$ form the vertices of a pseudo-hyperbolic regular $n$-gon centered at $\gamma$, potentially degenerating to a single point with multiplicity $n$.
\item There exists a $\gamma \in \mathbb{D}$ where the $n-1$ critical points of $B_n$ in $\mathbb{D}$ all coincide. 
\item Every competitor to $f$ is a symmetric competitor.
\end{enumerate}
\end{proposition}
The addition of item (5) above is a straightforward equivalence with (1) established by Proposition \ref{prop:lagrange}.

\section{Symmetry and uniqueness of image polygons}
We have shown that there is a group structure imposed on the competitor functions, but we can also show that structure translates into a symmetric structure on the image polygons as well. To do so, we require a couple of lemmas that relate the points $\lambda_k = \mu(\eta_k)$ to $\eta_k$ for $\mu \in \Gamma_{B_n}$.

\begin{lemma}\label{lem:difference}
Let $\mu$ be a M\"{o}bius transformation $\mu(z) = \frac{az + b}{cz + d}$, $\eta_1, \dots, \eta_{n+2}$ be cyclic, positively oriented, ordered points on $\mathbb{T}$, and $\lambda_k = \mu(\eta_k)$ Then, 
$$
\prod_{\substack{m = 1 \\ m \neq k}}^{n+2}\left(\lambda_m - \lambda_k\right) = \dfrac{(ad - bc)^{n+1}}{(c\eta_k + d)^{n}\prod_{m = 1}^{n+2}(c\eta_m + d)}\prod_{\substack{m = 1 \\ m \neq k}}^{n+2}(\eta_m - \eta_k).
$$
\end{lemma}

\begin{proof}
We may calculate that 
$$
\mu(z) - \mu(v) = \dfrac{(ad - bc)(z - v)}{(cz + d)(cv + d)}.
$$
Then, if we consider the product, we obtain
\begin{align*}
\prod_{\substack{m = 1 \\ m \neq k}}^{n+2}\left(\lambda_m - \lambda_k\right) & = \prod_{\substack{m = 1 \\ m \neq k}}^{n+2}\left(\mu(\eta_m) - \mu(\eta_k)\right) 
 = \prod_{\substack{m = 1 \\ m \neq k}}^{n+2} \dfrac{(ad - bc)(\eta_m - \eta_k)}{(c\eta_m + d)(c\eta_k + d)} \\
& = \dfrac{(ad - bc)^{n+1}}{(c\eta_k + d)^{n+1}\prod_{\substack{m = 1 \\ m \neq k}}^{n+2}(c\eta_m + d)}\prod_{\substack{m = 1 \\ m \neq k}}^{n+2}(\eta_m - \eta_k) \\
& = \dfrac{(ad - bc)^{n+1}}{(c\eta_k + d)^{n}\prod_{m = 1}^{n+2}(c\eta_m + d)}\prod_{\substack{m = 1 \\ m \neq k}}^{n+2}(\eta_m - \eta_k).
\end{align*}
\end{proof}
\begin{lemma}\label{lem:root swap}
Let $B_n(z) = \prod_{m=1}^{n}\dfrac{(z - p_m)}{(1-\overline{p_m}z)}$ be a finite Blaschke product of degree n with roots at $\lbrace p_1, \dots, p_n \rbrace$ in the unit disk. Let $\mu = \frac{az + b}{cz + d} \in \Gamma_{B_n}$ not be the identity. Furthermore, let $\pi$ be the permutation of the roots of $B_n$ imposed by $\mu$, and let $\kappa_j = d - \overline{p_j}b$. Then,
$$
1 - \overline{p_j}\mu(z) = \kappa_j \dfrac{1 - \overline{p_{\pi^{-1}(j)}}z}{cz+d},
$$
and
$$
\prod_{j=1}^{n} (1 - \overline{p_j}\mu(z)) = \dfrac{\prod_{j=1}^{n}\kappa_j}{(cz+d)^n}\prod_{j=1}^{n} (1 - \overline{p_{\pi^{-1}(j)}}z).
$$
\end{lemma}

\begin{proof}
We note that
\begin{align*}
1 - \overline{p_j}\mu(z)  = 1 - \overline{p_j} \dfrac{az + b}{cz + d} 
 = \dfrac{(c - a\overline{p_j})z + (d - b\overline{p_j})}{cz + d}. 
\end{align*}
We know that $ 1 - \overline{p_j}\mu(z) = 0$ if and only if the numerator $(c - a\overline{p_j})z + (d - b\overline{p_j}) = 0$. We also know $ 1 - \overline{p_j}\mu(z) = 0$ implies $\mu(z) = 1/\overline{p_j}$, or the root exists at $z^* = \mu^{-1}(1/\overline{p_j}) = 1/\overline{p_{\pi^{-1}(j)}}$, since $\mu$ permutes roots by $\pi$ as a consequence of $B_n \circ \mu = B_n$. 

Since the numerator shares roots with $1 - \overline{p_j}\mu(z)$, $z^*$ is a root of the numerator as well. Note that the numerator is a degree 1 polynomial in $z$, and so it admits a factorization with $(z - z^*)$. Then, we may write
\begin{align*}
1 - \overline{p_j}\mu(z) & = \dfrac{(c - a\overline{p_j})z + (d - b\overline{p_j})}{cz + d} \\
& = \dfrac{(c - a\overline{p_j})\left(z - \dfrac{1}{\overline{p_{\pi^{-1}(j)}}}\right)}{cz + d} \\
& = -\dfrac{c - a\overline{p_j}}{\overline{p_{\pi^{-1}(j)}}}\cdot \dfrac{1 - \overline{p_{\pi^{-1}(j)}}z}{cz+d} 
\end{align*}
All that remains is to show $-\frac{c - a\overline{p_j}}{\overline{p_{\pi^{-1}(j)}}}$ is the desired $\kappa_j$. Evaluating the identity at $z = 0$ gives us
\begin{align*}
1 - \overline{p_j}b & = -\dfrac{c - a\overline{p_j}}{\overline{p_{\pi^{-1}(j)}}} \cdot \dfrac{1}{d},
\end{align*}
which implies
\begin{align*}
-\dfrac{c - a\overline{p_j}}{\overline{p_{\pi^{-1}(j)}}}  = d - \overline{p_j}b 
= \kappa_j.
\end{align*}
The statement over products follows immediately. 
\end{proof}

\begin{lemma}\label{lem:center}
Let $\mu = \frac{az + b}{cz + d}$ be a M\"{o}bius transformation with center $w_\mu = -b/a$ and $\eta_1, \dots, \eta_{n+2}$ be ordered points on $\mathbb{T}$. Then 
$$
\prod_{m=1}^{n+2}(a\eta_m + b) = a^{n+2}\prod_{m=1}^{n+2}\eta_m \prod_{m=1}^{n+2}(1 - w_\mu \overline{\eta_m}).
$$
\end{lemma}

\begin{proof}
The calculation follows immediately from pulling $a$ and $\eta_m$ from the binomial and substituting $1/\eta_m = \overline{\eta_m}$. 
\end{proof}
\begin{theorem}\label{thm:degn c}
Let $f$ be a harmonic extension of a step function satisfying \Uconds with complex dilatation $B_n(z) = \prod_{j = 1}^{n}\dfrac{(z - p_j)}{1-\overline{p_j}z}$ a finite Blaschke product of degree $n$ with roots at $\lbrace p_j\rbrace$ for $j = 1, \dots, n$. Let $\mu(z) = \dfrac{az + b}{cz + d}$ be a M\"{o}bius transformation such that $B_n \circ \mu = B_n$. Let $w_\mu = -b/a$ be the center of $\mu$. Fix $n+2$ ordered points $\eta_1, \dots, \eta_{n+2}$ on the unit circle, and let $\lambda_k = \mu(\eta_k)$ be the jump points to a symmetric competitor $F$ to $f$. Lastly, let $d_{\eta_k}$ and $d_{\lambda_k}$ denote the corresponding side vectors of the two polygons, given by
$$
d_{\eta_k} = -i\tau \dfrac{\prod_{j=1}^{n}\left( 1 - \overline{p_j}\eta_k \right) \prod_{m = 1}^{n+2}\eta_m}{\prod_{m\neq k}\left(\eta_m - \eta_k \right)},
$$
where $\tau$ is the positive, real constant fixed by $f_z(0) = 1$. Then, there is a complex constant
$$
c_\mu = \dfrac{a^{n+2}\prod_{j = 1}^{n}\kappa_j}{(ad - bc)^{n+1}}\cdot \prod_{k=1}^{n+2}\left(1 - w_\mu \overline{\eta_k}\right),
$$
such that
$$
d_{\lambda_{k}} = c_\mu d_{\eta_k}, \text{ for all } k = 1, \dots, n+2.
$$
\end{theorem}

\begin{proof}
We examine the ratio $d_{\lambda_k}/d_{\eta_k}$. The proof is a telescoping simplification after applying the above lemmas. We apply Lemmas \ref{lem:difference} and \ref{lem:root swap} in the second line, and then Lemma \ref{lem:center} in the fifth line.

\begin{align*}
\frac{d_{\lambda_k}}{d_{\eta_k}} & = \frac{\prod_{j=1}^{n}\bigl(1 - \bar{p}_j\lambda_k\bigr)\prod_{m=1}^{n+2}\lambda_m \Big/ \prod_{\substack{m=1\\m\neq k}}^{n+2} \bigl(\lambda_m - \lambda_k\bigr)}{\prod_{j=1}^{n}\bigl(1 - \bar{p}_j\,\eta_k\bigr)\,\prod_{m=1}^{n+2}\eta_m\Big/ \prod_{\substack{m=1\\m\neq k}}^{n+2}\bigl(\eta_m - \eta_k\bigr)}\\
& = \dfrac{\prod_{j = 1}^{n} \kappa_j \cdot \prod_{m = 1}^{n+2}\left(a\eta_m+b\right)\cdot\left(c\eta_k + d\right)^{n+1}\cdot \prod_{\substack{m=1\\m\neq k}}^{n+2}\left( c\eta_m + d\right)}{\prod_{m = 1}^{n+2} \eta_m \cdot (c\eta_k + d)^n \cdot \prod_{m = 1}^{n+2}(c\eta_m + d) \cdot (ad - bc)^{n+1}} \\
& = \dfrac{\prod_{j = 1}^{n} \kappa_j \cdot \prod_{m = 1}^{n+2}\left(a\eta_m+b\right) \cdot\left(c\eta_k + d\right)^{n}\cdot\prod_{m=1}^{n+2}\left( c\eta_m + d\right)}{\prod_{m = 1}^{n+2} \eta_m \cdot (c\eta_k + d)^n \cdot \prod_{m = 1}^{n+2}(c\eta_m + d) \cdot (ad - bc)^{n+1}} \\
& = \dfrac{\prod_{j = 1}^{n} \kappa_j \cdot \prod_{m = 1}^{n+2}\left(a\eta_m+b\right)}{\prod_{m = 1}^{n+2} \eta_m \cdot (ad - bc)^{n+1}} \\
& = \dfrac{\prod_{j = 1}^{n} \kappa_j \cdot a^{n+2} \cdot \prod_{m=1}^{n+2}\eta_m \cdot \prod_{m = 1}^{n+2}\left(1 - w_\mu\overline{\eta_m}\right)}{\prod_{m = 1}^{n+2} \eta_m \cdot (ad - bc)^{n+1}} \\
& = \dfrac{\prod_{j = 1}^{n} \kappa_j \cdot a^{n+2} \cdot \prod_{m = 1}^{n+2}\left(1 - w_\mu\overline{\eta_m}\right)}{(ad - bc)^{n+1}} \\
& = \dfrac{a^{n+2}\cdot\prod_{j = 1}^{n} \kappa_j}{(ad - bc)^{n+1}}\prod_{m = 1}^{n+2}\left(1 - w_\mu\overline{\eta_m}\right). 
\end{align*}
\end{proof}

\begin{figure}[htbp]
    \centering
    \begin{subfigure}[t]{\textwidth}
        \centering
        \includegraphics[width=\textwidth,height=0.52\textheight,keepaspectratio]{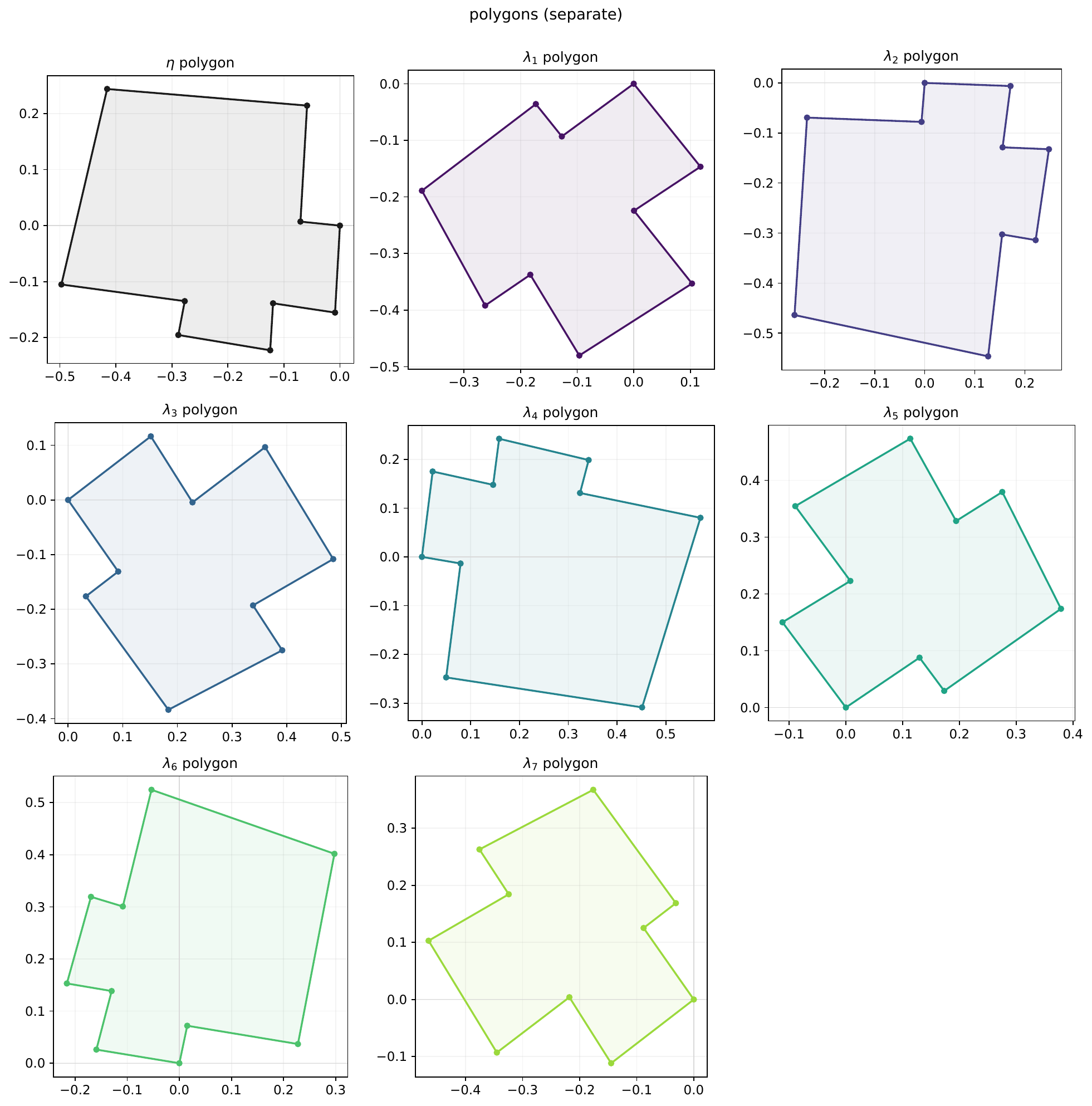}
        \caption{Set of image polygons}
        \label{fig:symmetric polygon set}
    \end{subfigure}
    
    \vspace{1em}
    
    \begin{subfigure}[t]{\textwidth}
        \centering
        \includegraphics[width=\textwidth,height=0.32\textheight,keepaspectratio]{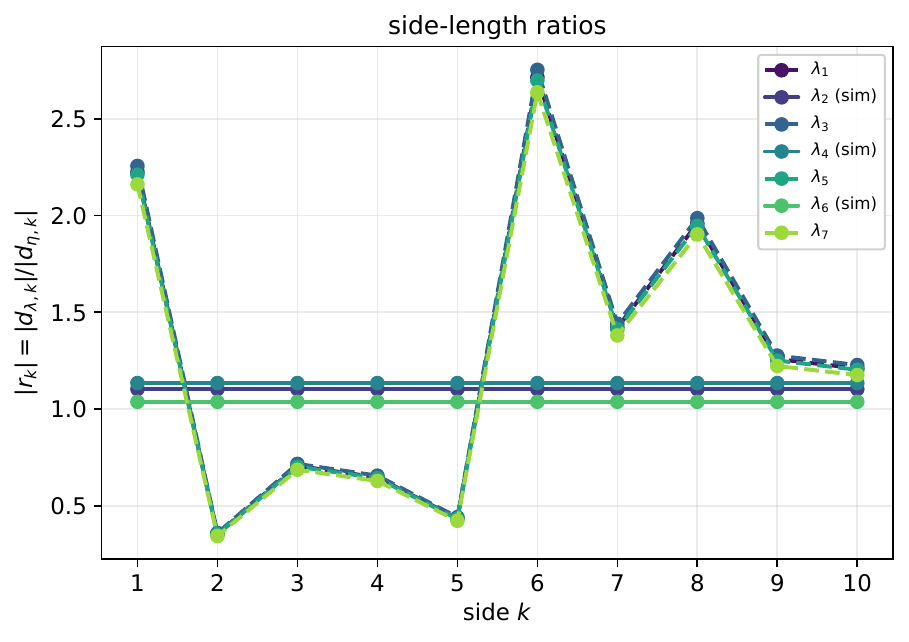}
        \caption{Ratio of lengths of side vectors of the eta polygon with each competing polygon}
        \label{fig:symmetric polygon side ratios}
    \end{subfigure}
    \caption{Pictured is the set of competing image polygons with symmetric structure. The common Blaschke dilatation is of degree $8$, and the order of the M\"{o}bius symmetry is 4. The set of competitors shows a clear coset structure with two cosets.}
    \label{fig:symmetric-polygons}
\end{figure}

This symmetrical polygon relationship can be seen in Figure \ref{fig:symmetric-polygons}. This example was constructed using the decomposition result (5) of Theorem \ref{thm:gamma structure}, where $B_8 = B_2 \circ B_4$. The factor $B_4$ has a root with multiplicity 4, $\gamma = -0.006178 + 0.106260i$, and the roots of $B_2$ are $0.175000$ and $-0.350250 + 0.320858i$. Here, the coset structure is visible both in the polygon images themselves and in the graph of the ratio of side lengths $\vert r_k\vert = \vert \frac{d_{\lambda_k}}{d_{\eta_k}}\vert $. 

With this structure, we can restrict the potential for these symmetric competitors to create a failure of uniqueness. We note that this next theorem only generally holds for symmetric competitors and makes no claims about non-symmetric competitors in separate cosets from the $\eta$ polygon.

\begin{theorem}\label{thm:nUniqueness}
Assume $f$ such that conditions \Uconds{} hold with Blaschke dilatation of degree $n$. Then, $f$ is unique among symmetric competitors unless $c_\mu$ is a root of unity for $z^{n+2}$ and $\Omega_{n+2}$ has $\Arg(c_\mu)$-rotational symmetry.
\end{theorem}

\begin{proof}
Let $F$ be a symmetric competitor function to $f$ with ordered jump points $\lbrace\lambda_1, \dots, \lambda_{n+2}\rbrace$ on the unit circle. In order for $F$ to map onto the same $\Omega_{n+2}$, its side vectors $d_{\lambda_k}$ must match the side vectors of $\eta_k$ up to some integer shift. That is to say, there exists some fixed shift $s$ such that $d_{\lambda_k} = d_{\mu(\lambda_k)} = d_{\eta_{k+s}}$ for all $k$. But, since Theorem \ref{thm:degn c} applies, $d_{\lambda_k} = c_\mu \cdot d_{\eta_k}$. Then,
$$
c_\mu \cdot d_{\eta_k} = d_{\eta_{k+s}}
$$
for all $k$. Taking the product over all $k$, we obtain
$$
\prod_{k = 1}^{n+2} c_\mu d_{\eta_k} = \prod_{k = 1}^{n+2} d_{\eta_{k+s}}.
$$
Then,
$$
c_\mu^{n+2} = 1,
$$
so $c_\mu$ must be a $z^{n+2}$ root of unity. Furthermore, since the shift $s$ rotates each side vertex by a fixed $\Arg(c_\mu)$, $\Omega_{n+2}$ must have such a rotational symmetry. 
\end{proof}

We can apply this theorem to immediately get a full characterization of uniqueness for the $n = 2$ case. Note that this result is a general uniqueness result since all competing functions are symmetric.  

\begin{corollary}\label{cor:2Uniqueness}
Assume $f$ such that uniqueness conditions \Uconds{} hold with Blaschke dilatation of degree $2$, $B_2 = \frac{(z - p_1)(z - p_2)}{(1 - \overline{p_1}z)(1 - \overline{p_2}z)}$. Then, $B_2$ is symmetric with respect to a particular M\"{o}bius transformation $\varphi$, and $f$ is unique unless:
\begin{enumerate}
\item the constant $c_\varphi = 1$;
\item the constant $c_\varphi = -1$ and $\Omega_{4}$ is a parallelogram;
\item the constant $c_\varphi = \pm i$ and $\Omega_{4}$ is a square.
\end{enumerate}
\end{corollary}

\begin{proof}
In the $n=2$ case, there is only a single competing function $F$, and this function is always a symmetric competitor. To see this, we explicitly construct the desired M\"{o}bius transformation $\varphi$ and show that all Blaschke products of degree 2 are symmetric with respect to $\varphi$. 

Let $N = p_1\left(1 - \vert p_2\vert^2\right) + p_2\left(1 - \vert p_1\vert^2\right)$ and $D = 1 - \vert p_1p_2\vert^2 > 0$. Then, let $\varphi(z) = \frac{az + b}{cz + d} = \frac{Dz - N}{\overline{N}z - D}$ be a M\"{o}bius transformation. Immediately, we see $\varphi$ admits the canonical disk automorphism representation $\frac{z - N/D}{(\overline{N}/D)z - 1}$. Furthermore, a calculation gives

$$
\varphi(p_1) = \dfrac{-(1-\vert p_1\vert^2)(1-p_1\overline{p_2})p_2}{-(1-\vert p_1\vert^2)(1-p_1\overline{p_2})} = p_2.
$$
The same calculation holds for $\varphi(p_2)$, so $\varphi$ swaps the roots of $B_2$. These two facts show that $\varphi$ is an automorphism of the unit disk as well as an involution.

Then, since $\varphi$ is a disk automorphism, $B_2 \circ \varphi$ is a Blaschke product of degree 2. Furthermore, $B_2 \circ \varphi$ has the same roots as $B_2$, due to the root swapping property of $\varphi$, so $B_2 \circ \varphi = e^{i\theta}B_2$ for some $0 \leq \theta < 2\pi$. Since $\varphi$ is an involution, it is elliptical and has a single fixed point $\gamma$ on the unit disk. Furthermore, this $\gamma$ is not a root of $B_2$. Then, we have
\begin{align*}
B_2(\gamma) = B_2(\varphi(\gamma)) 
 = e^{i\theta}B_2(\gamma)
\end{align*}
Then, $e^{i\theta} = 1$, and so $B_2 \circ \varphi = B_2$ for any finite Blaschke product of degree $2$. Furthermore, $\varphi \in \Gamma_{B_2}$, so the single competitor function $F$ must be a symmetric competitor to $f$. Theorem \ref{thm:nUniqueness} applies. 

By Theorem \ref{thm:nUniqueness}, for uniqueness of $f$ to fail, $c_\varphi$ must be a $z^4 = 1$ root of unity and $\Omega_4$ must have the appropriate rotational symmetry. The $z^4 = 1$ roots of unity are $\pm 1$ and $\pm i$. Only parallelograms have the appropriate rotational symmetry for a rotation by $-1$, and only squares have the appropriate rotational symmetry for a rotation of $\pm i$. 
\end{proof}

By the result of \citep{Weitsman2000}, it is known that uniqueness holds for $f$ onto a convex $n+2$-gon when the dilatation of $f$ is $z^n$. By Theorem \ref{thm:nUniqueness}, we may drop the convexity assumption.

\begin{corollary}\label{cor:WeitsmanExtension}
Assume $f$ such that uniqueness conditions \Uconds{} hold with Blaschke dilatation $B_n(z) = z^n$ and $n \geq 3$. Then $f$ is unique.
\end{corollary}

\begin{proof}
For $B_n(z) = z^n$, $B_n$ has a single critical point at the origin with multiplicity $n-1$, so Proposition \ref{prop:order n} applies. In particular, every competitor $F_j$, $j = 1, \dots, n-1$ to $f$ is a symmetric competitor.

Take the symmetric M\"{o}bius transformation to be $\mu(z) = \tfrac{az + b}{cz + d} = e^{2\pi i/n} z$ so that $a = e^{2\pi i/n}, b = 0, c = 0, d = 1$. Since $B_n \circ \mu = B_n$, Theorem \ref{thm:degn c} holds, and we calculate that $c_\mu = e^{2\pi i/n}$. Theorem \ref{thm:nUniqueness} holds as well. For each competitor $F_j$, their associated branch map is $\mu^j = e^{2\pi i j/n} z$, $j = 1, \dots, n-1$, and $c_{\mu^j} = e^{2\pi i j/n}$. When $n$ is odd, there is no $j$ such that $\left(e^{2\pi i j/n}\right)^{n+2} = 1$,  so $f$ is unique among all competitors. When $n$ is even, there is exactly one $j$ such that $\left(e^{2\pi i j/n}\right)^{n+2} = 1$, and that is $j = n/2$. We consider such a competitor $F_{n/2}$ to $f$, mapping onto the same polygon $\Omega_{n+2}$. 

We may calculate $c_{\mu^{n/2}}=e^{\pi i}=-1$, so $d_{\lambda_{k}} = -d_{\eta_{k}}$ for all $k$. Furthermore, since $F_{n/2}$ and $f$ map onto the same polygon $\Omega_{n+2}$, there exists a fixed integer shift $0 \leq s < n+2$ such that $d_{\lambda_{k}} = d_{\eta_{k + s}}$ for all $k$. Combining the two equations, we obtain $d_{\eta_{k + s}} = -d_{\eta_{k}}$, and if we double the shift $s$, we get $d_{\eta_{k + 2s}} = d_{\eta_{k}}$, so the sides of $\Omega_{n+2}$ repeat with period $2s$ and with period $n+2$. Then, the sides of $\Omega_{n+2}$ must also repeat with a period of $g := \gcd(2s, n+2)$. If this $g$ were less than $n+2$, then $v_{k+g} = v_{k}$ would be a repeated vertex, which is not allowed on $\Omega_{n+2}$, so $g = n+2$. This is equivalent to saying $(n+2) | 2s$, and we know $0 \leq s < n+2$, so either $s = 0$ or $s = \tfrac{n+2}{2}$. If $s = 0$, then $d_{\eta_{k}} = -d_{\eta_{k}}$, which is not possible on $\Omega_{n+2}$, so $s = \tfrac{n+2}{2}$ is forced. 

Take $\eta_k = e^{i\theta_k}$ for all $k$, and then let $\alpha_k = \theta_{k+1} - \theta_k$, let $\beta_k$ be the total change in angle between $B_n(\eta_k)$ and $B_n(\eta_{k+1})$ accounting for the $n$-covering of $\mathbb{T}$ by $B_n$, and let $\delta_{k}$ be the interior angle of $\Omega_{n+2}$ at $v_k$. Then, $d_{\eta_{k + s}} = -d_{\eta_{k}}$ gives us
$$
\dfrac{d_{\eta_{k + s + 1}}}{d_{\eta_{k + s}}} = \dfrac{-d_{\eta_{k + 1}}}{-d_{\eta_{k}}} = \dfrac{d_{\eta_{k + 1}}}{d_{\eta_{k}}},
$$
so $\delta_{k+s} = \delta_k$. Then, we get $\beta_{k+s} = \beta_k$, since $\delta_p = \tfrac{1}{2}\beta_p$, and $\alpha_{k + s} = \alpha_k$, since $\alpha_p = \beta_p/n$. 

To close, consider the half-sum $S_k = \sum_{p=k}^{k + s - 1} \alpha_p$. The difference between consecutive half-sums is
$$
S_{k+1} - S_k = \sum_{p=k+1}^{k + s} \alpha_p - \sum_{p=k}^{k + s - 1} \alpha_p = \alpha_{k+s} - \alpha_k = 0, 
$$
so $S_k$ is constant for all $k$. In particular, since $S_k + S_{k+s} = 2\pi$, $S_k = \pi$ for all $k$. Then, $\alpha_{k+s} = \alpha_k$ implies
\begin{align*}
\theta_{k+s} & = \theta_k + \theta_{k+s+1} - \theta_{k+1} \\
& = \theta_k + S_{k+1} \\
& = \theta_k + \pi. 
\end{align*}
Then, $\eta_{k+s} = -\eta_k$ for all $k$. Furthermore, $\lambda_k = \mu^{n/2}(\eta_k) = e^{\pi i}\eta_k = -\eta_k$, so $\lambda_k = \eta_{k+s} \in \Gamma$ for all $k$. Then $\Lambda = \Gamma$, $F_{n/2} = f$, and $f$ is unique for all $n$.
\end{proof}

While Theorem \ref{thm:nUniqueness} does not provide a full uniqueness result for a given stratum of $n$ outside of the $n = 2$ case, it does neatly describe the sharpest threat to uniqueness for any given $f$: the structural symmetry due to M\"{o}bius symmetry for certain Blaschke dilatations. This structural symmetry does not cause uniqueness to fail outside of the conditions described in Theorem \ref{thm:nUniqueness}. What remains is potential obstructions to uniqueness given by non-symmetric competitors, and this can also be restricted. 

\section{Non-symmetric competitors}
We can provide some results on the uniqueness of $f$ among non-symmetric competitors. First, we establish a lemma that will be needed below. 

\begin{figure}[htbp]
    \centering
    \begin{subfigure}[t]{0.85\textwidth}
        \centering
        \includegraphics[width=\textwidth,height=0.52\textheight,keepaspectratio]{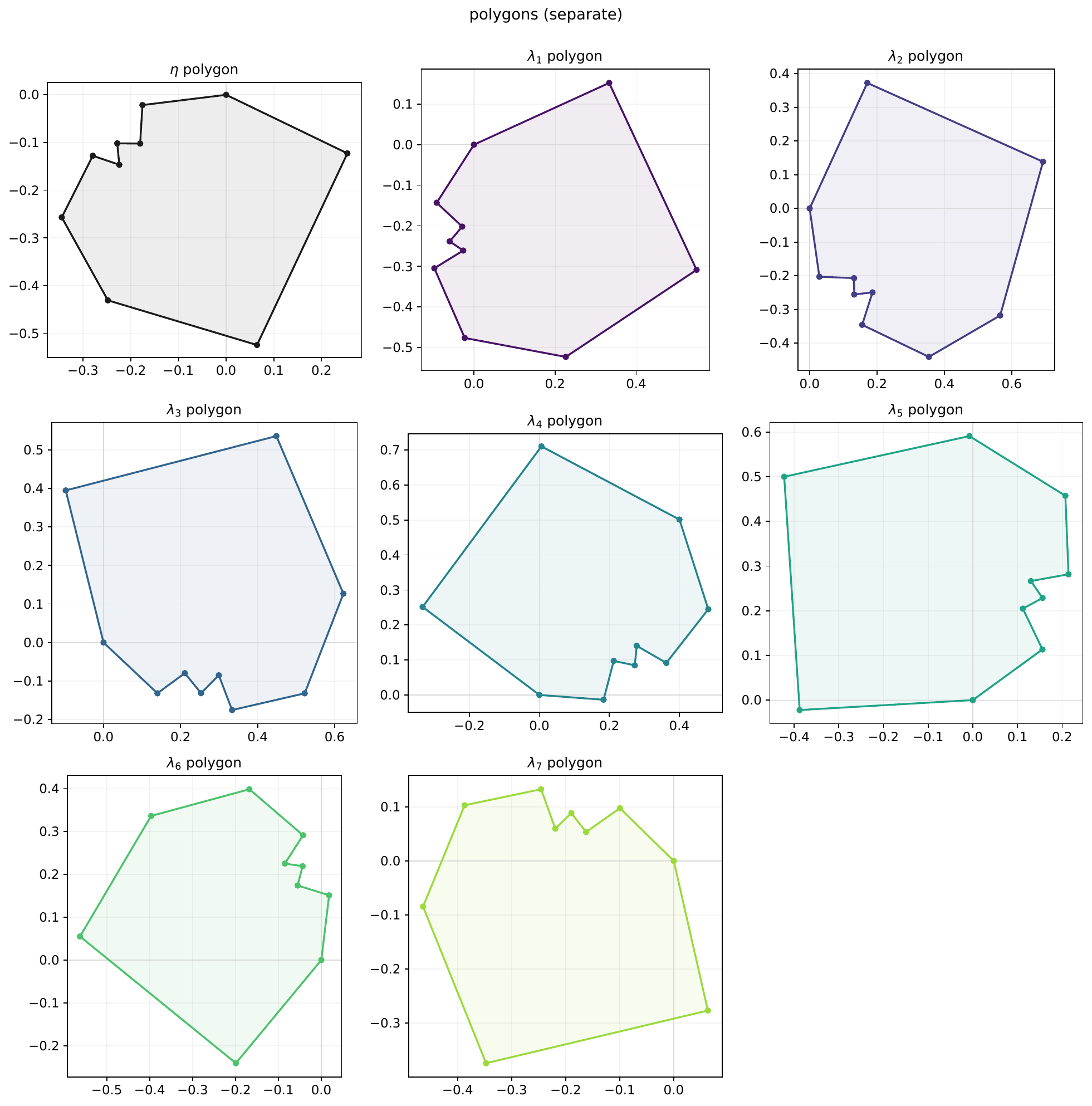}
        \caption{Set of non-symmetric image polygons}
        \label{fig:non-symmetric polygon set}
    \end{subfigure}
    
    \vspace{1em}
    
    \begin{subfigure}[t]{0.8\textwidth}
        \centering
        \includegraphics[width=\textwidth,height=0.32\textheight,keepaspectratio]{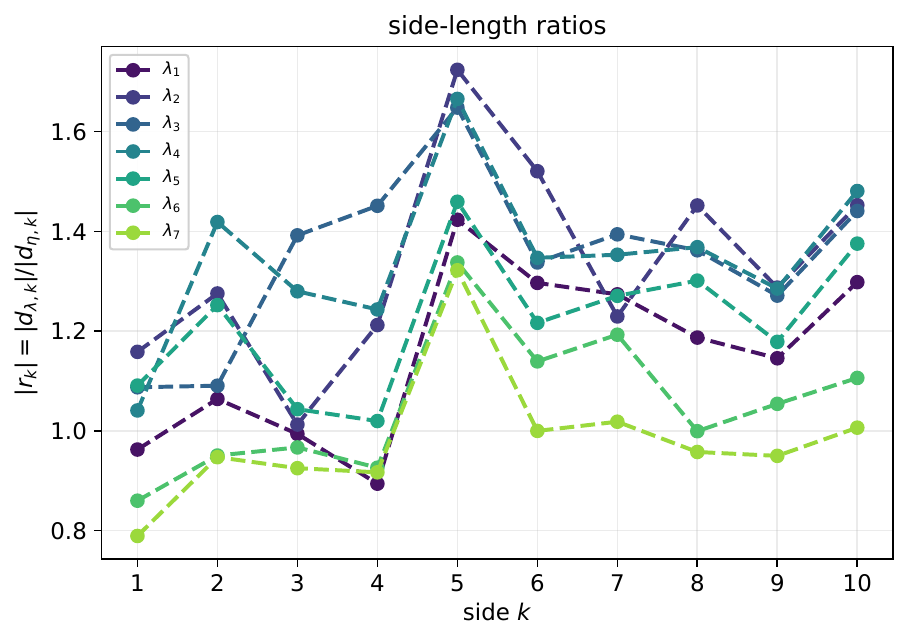}
        \caption{Ratio of lengths of side vectors of the eta polygon with each competing polygon}
        \label{fig:non-symmetric polygon side ratios}
    \end{subfigure}
    \caption{Pictured is the set of competing image polygons with no symmetric structure. Their common Blaschke dilatation is of degree $8$, but since their Blaschke dilatation admits no M\"{o}bius symmetry, the polygons inherit no similarity.}
    \label{fig:non-symmetric-polygons}
\end{figure}

\begin{lemma}\label{lem:index lock}
For any admissible configuration $\Gamma$ and any competing cycle $\Lambda$ and some shift $s \in \lbrace 0, 1, \dots, n+1\rbrace$,
there exists a real constant $\beta$ (independent of $k$) and positive reals $\rho_k$
such that
\[
d_{\lambda_{k+s}} = e^{i\beta} \rho_k \, d_{\eta_{k}} \quad \text{for all } k.
\]
\end{lemma}

\begin{proof}
By the identity $\text{Im}\lbrace\sqrt{B_n(\eta_k)}d\hat{f}\rbrace = 0\text{ (mod } \pi\text{)}$ \citep[Theorem 3.6]{BshoutyHengartner1997}, we know that $d_{\eta_k}$ is parallel to $d_{\lambda_k}$, possibly with reversed direction. Immediately, we also know that $\Omega_{n+2}$ is equiangular to all competing polygons. Then, for any fixed integer $s$ and all $k$, $\beta$ is the sum of all polygon angles between $d_{\eta_{k}}$ and $d_{\eta_{k+s}}$ and 
$$
\Arg \left(d_{\lambda_{k+s}}\right) = \beta + \Arg \left(d_{\eta_{k}}\right).
$$
Then, for some collection of real $\lbrace \rho_1, \dots, \rho_{n+2}\rbrace$, we may write
$$
d_{\lambda_{k+s}} = e^{i\beta} \rho_k d_{\eta_k}. 
$$
\end{proof}

\begin{theorem}\label{thm:cross ratio}
Let $\sigma^j$ ($j = 1, \dots, n-1$) be the $j$-th branch map of $B_n$ on $\mathbb{T}$ given by $\sigma^j(\eta) = B_n^{-1}(B_n(\eta) \cdot e^{j2\pi i})$ for $\eta \in \mathbb{T}$. Note that the generator $\alpha$ of $G_{B_n}$ is the single-branch shift $\sigma^1$, and $\alpha^j = \sigma^j$ for each $j$. Write
$$
g(x, y) = \frac{x - y}{\sigma^j(x) - \sigma^j(y)}, \qquad h(z) = \frac{\prod_{m=1}^n (1 - \bar{p}_m \sigma^j(z))}{\prod_{m=1}^n (1 - \bar{p}_m z)},
$$
The per-side ratio
$$
R_k = h(\eta_k) \prod_{m \neq k} g(\eta_m, \eta_k)
$$
is constant in $k$ for \textit{every} admissible configuration $\{\eta_k\}$ if and only if
$\sigma^j$ is a M\"{o}bius automorphism of $\mathbb{D}$ satisfying $B_n \circ \sigma^j = B_n$,
i.e., $\sigma^j \in \Gamma_B$.
\end{theorem}

\begin{proof}
The reverse direction is settled by Theorem \ref{thm:degn c}. If $\mu \in \Gamma_B$, then $d_{\mu(\eta_k)} = c_\mu d_{\eta_k}$ for all $k$, where $c_\mu$ is constant. Then $R_k = c_\mu$ for all $k$ and all admissible configurations.

In the forward direction, assume $R_k$ is constant for all $k$ and every admissible configuration. Then, we fix $k \neq l$ and consider $R_k / R_l$. We will allow a single point, $\eta_t$, to move freely on the arc between $\eta_k$ and $\eta_l$. Then,
\begin{align*}
\dfrac{R_k}{R_l}  = \dfrac{h(\eta_k)\prod_{m \neq k} g(\eta_m, \eta_k)}{h(\eta_l)\prod_{m \neq k} g(\eta_m, \eta_l)} 
 = \dfrac{h(\eta_k) g(\eta_t, \eta_k)}{h(\eta_l) g(\eta_t, \eta_l)}
\end{align*}
Since $R_k$ is constant for all $k$ and all admissible configurations, $R_k / R_l = 1$ even as $\eta_t$ is allowed to roam on the arc between $\eta_k$ and $\eta_l$. Furthermore, since $h$ is independent of $\eta_t$, we need only consider the constant $g(\eta_t, \eta_k)/g(\eta_t, \eta_l)$. This may be written as
$$
\dfrac{g(\eta_t, \eta_k)}{g(\eta_t, \eta_l)} = \dfrac{(\eta_t - \eta_k)(\sigma^j(\eta_t) - \sigma^j(\eta_l))}{(\eta_t - \eta_l)(\sigma^j(\eta_t) - \sigma^j(\eta_k))}.
$$
Then, evaluate this ratio at two separate points $\eta_{t_1}$ and $\eta_{t_2}$ on the $\eta_t$ arc. These two evaluations are equal, so 
\begin{align*}
\dfrac{(\eta_{t_1} - \eta_k)(\sigma^j(\eta_{t_1}) - \sigma^j(\eta_l))}{(\eta_{t_1} - \eta_l)(\sigma^j(\eta_{t_1}) - \sigma^j(\eta_k))} & = \dfrac{(\eta_{t_2} - \eta_k)(\sigma^j(\eta_{t_2}) - \sigma^j(\eta_l))}{(\eta_{t_2} - \eta_l)(\sigma^j(\eta_{t_2}) - \sigma^j(\eta_k))}
\end{align*}
which gives
\begin{align*}
\dfrac{(\eta_{t_1} - \eta_k)(\eta_{t_2} - \eta_l)}{(\eta_{t_1} - \eta_l)(\eta_{t_2} - \eta_k)} & = \dfrac{(\sigma^j(\eta_{t_1}) - \sigma^j(\eta_k))(\sigma^j(\eta_{t_2}) - \sigma^j(\eta_l))}{(\sigma^j(\eta_{t_1}) - \sigma^j(\eta_l))(\sigma^j(\eta_{t_2}) - \sigma^j(\eta_k))}.
\end{align*}
But then we have the cross ratio $(\eta_{t_1}, \eta_{t_2}, \eta_k, \eta_l)$ is preserved by $\sigma^j$. Note that any quadruple of points on $\mathbb{T}$ is obtainable as an admissible configuration, since $\eta_k$ and $\eta_l$ are arbitrary and $\eta_{t_1}$ and $\eta_{t_2}$ can roam freely on the arc between them. Since any four points on $\mathbb{T}$ may be chosen, $\sigma^j$ preserves all cross ratios on $\mathbb{T}$. Then, $\sigma^j$ is a M\"{o}bius transformation or an anti-M\"{o}bius transformation. But $\sigma^j$ preserves the orientation, since it maps ordered cycles onto cycles with the same order, so the anti-M\"{o}bius case is excluded. Since $\sigma^j$ is a branch map, it also satisfies $B_n \circ \sigma^j = B_n$. 
\end{proof}
We note that this holds for any admissible configuration, not merely symmetric ones, and it rules out systemic constancy for non-M\"{o}bius branch maps. However, it does not rule out accidental constancy for specific Blaschke dilatations with specific configurations. We can, however, restrict such accidental failures of uniqueness to a set of measure zero in the space of admissible configurations. 

\begin{corollary}\label{cor:measure zero}
For any non-M\"{o}bius branch function $\sigma^j$ ($j = 1, \dots, n-1$) of $B_n$ on $\mathbb{T}$, the set of admissible configurations $\lbrace\Gamma\rbrace$ for which $\sigma^j$ produces a competitor onto the same polygon $\Omega_{n+2}$ as $f$ has measure zero in the configuration space.
\end{corollary}

\begin{proof}
We may consider $R_k / R_l$ as a real-analytic function of $(\theta_1, \dots, \theta_{n+2})$ where $\eta_k = e^{i\theta_k}$. The configuration space is therefore $U = \lbrace\theta_1 < \dots < \theta_{n+2} < \theta_1 + 2\pi\rbrace \subset \mathbb{R}^{n+2}$. The ratio function is real-analytic due to the fact that $R_k / R_l$ is formed from real-analytic functions by products and quotients. We specifically note that $\sigma^j(\eta_k)$ is real-analytic by the inverse function theorem. To see this, restrict $B_n$ to the unit circle. Then $B_n|_{\mathbb{T}}$ is a local diffeomorphism with no critical points on $\mathbb{T}$, because the angular velocity of $B_n$ on $\mathbb{T}$ is never zero. Then, $B_n|_\mathbb{T}$ is a local real-analytic function whose inverse is $\sigma^j$, so $\sigma^j$ is real-analytic in $\theta_m$. 

Then, $R_k / R_l$ is a product and ratio of real-analytic functions and is itself real analytic in $(\theta_1, \dots, \theta_{n+2})$. By Theorem \ref{thm:cross ratio}, $R_k / R_l \neq 1$ everywhere in the configuration space for any non-M\"{o}bius $\sigma^j$. Then $r := R_k/R_l - 1$ is real-analytic on $U$ and not identically zero. Consider the characteristic function $\mathbf{1}_{r=0}$. By Fubini's theorem we evaluate $\int \mathbf{1}_{r=0}\, d\theta_1 \dots d\theta_{n+2}$ inductively from the inside out. For almost every fixed $(\theta_1, \dots, \theta_{n+1})$, the slice $r(\theta_1, \dots, \theta_{n+1})$ is a real-analytic function of $\theta_{n+2}$ alone that is not identically zero, hence has only isolated zeros, so $\int \mathbf{1}_{r=0}\, d\theta_{n+2} = 0$ a.e. Inducting outward, each subsequent slice integral is zero almost everywhere, and the full integral is zero. Hence the zero set of $r$ has measure zero in $U$.
\end{proof}

If we consider the space of possible polygons instead of the space of configurations, we may derive another result restricting failures of uniqueness. 

\begin{theorem}\label{thm:semi-algebraic polygons}
Let $B_n$ be a finite Blaschke product of degree $n$, and denote by $\mathcal{P}$
the space of simple $(n+2)$-gons (polygons whose vertices are ordered counterclockwise and all side vectors are non‑zero). There exists a proper semi‑algebraic subset
$\mathcal{E}\subset\mathcal{P}$, depending on $B_n$, such that for every
$\Omega_{n+2}\in\mathcal{P}\setminus\mathcal{E}$ and for any univalent sense‑preserving harmonic mapping $f:\mathbb{D} \to \Omega_{n+2}$ that satisfies the normalizations $f(0)=0,\;f_z(0)=1$ and has complex dilatation $B_n$, the following are equivalent:
\begin{enumerate}
\item $f$ is the unique mapping onto $\Omega_{n+2}$ with dilatation $B_n$; 
\item either the M\"obius automorphism group $\Gamma_B = \lbrace\mathrm{id}\rbrace$, or for every $\mu \in \Gamma_B$ with $\mu \neq \mathrm{id}$, it is not the case that both $c_{\mu}^{n+2} = 1$ and $\Omega_{n+2}$ is invariant under rotation by $\Arg(c_\mu)$.
\end{enumerate}
\end{theorem}

\begin{remark*}
In particular, for polygons outside of the set $\mathcal{E}$, uniqueness fails only through a M\"{o}bius symmetry of $B_n$, where there is some $\mu \in \Gamma_B$ that is not the identity and $\Omega_{n+2}$ is invariant under rotation by $\Arg(c_\mu)$. If $\Gamma_B = \lbrace \mathrm{id} \rbrace$, then $f$ is unique for every $\Omega_{n+2} \in \mathcal{P}\setminus\mathcal{E}$.
\end{remark*}

\begin{proof}
Let $\Gamma=\{\eta_1,\dots,\eta_{n+2}\}\subset\mathbb{T}$ be the jump points of $f^*$.
If another admissible mapping $F\neq f$ exists, its jump set
$\Lambda=\{\lambda_1,\dots,\lambda_{n+2}\}$ satisfies
$B_n(\lambda_k)=B_n(\eta_k)$. By \citep[Corollary 2.4]{BHRW2026}, the only
possible $\Lambda$ are obtained from the $n-1$ non‑trivial branch maps
$\sigma^j(\eta)=B_n^{-1}\bigl(B_n(\eta) \cdot e^{j2\pi i }\bigr)$,
$j=1,\dots,n-1$ and
$\lambda_k=\sigma^j(\eta_k)$. If $\sigma^j\in\Gamma_B$ we say $F$ a symmetric competitor, otherwise it is a non‑symmetric competitor. We consider first the case of symmetric competitors.

Assume $\mu\in\Gamma_B\setminus\{\mathrm{id}\}$ and $\lambda_k=\mu(\eta_k)$.
By Theorem \ref{thm:degn c} there is a constant $c_\mu \neq 0$ such that
$d_{\lambda_k}=c_\mu\,d_{\eta_k}$ for all $k$. Because $F$ maps onto the same
polygon $\Omega_{n+2}$, the side vectors of $F$ are the same sequence $\{d_k\}$ up to
a cyclic shift $s$: $d_{\lambda_k}=d_{k+s}$ (indices modulo $n+2$). Hence

\begin{equation}
d_{k+s}=c_\mu\,d_k \qquad (k=1,\dots,n+2).
\end{equation}

It follows from 
$$
\prod_{k=1}^{n+2}d_{k+s}=c_\mu^{\,n+2}\prod_{k=1}^{n+2}d_{k}
$$ 
that $c_\mu^{\,n+2}=1$, so $c_\mu$ is an $(n+2)$-th root of unity. If $s \not \equiv 0$, the polygon has rotational symmetry of $\Arg(c_\mu)$. If $s = 0$, we obtain $d_k=c_\mu d_k$, and thus $c_\mu=1$. Consequently, a symmetric competitor yields a different mapping onto the same $\Omega_{n+2}$ exactly when $c_\mu=1$, or $c_\mu^{\,n+2}=1$ and $\Omega_{n+2}$
has the corresponding rotational symmetry. Let $\mathcal{E}_{\mathrm{sym}}$ be the set of polygons satisfying one of these algebraic conditions. It is a proper semi‑algebraic subset of $\mathcal{P}$. We now consider the case of non‑symmetric competitors. 

\begin{figure}[htbp]
    \centering
    \begin{subfigure}[t]{0.9\textwidth}
        \centering
        \includegraphics[width=\textwidth,height=0.4\textheight,keepaspectratio]{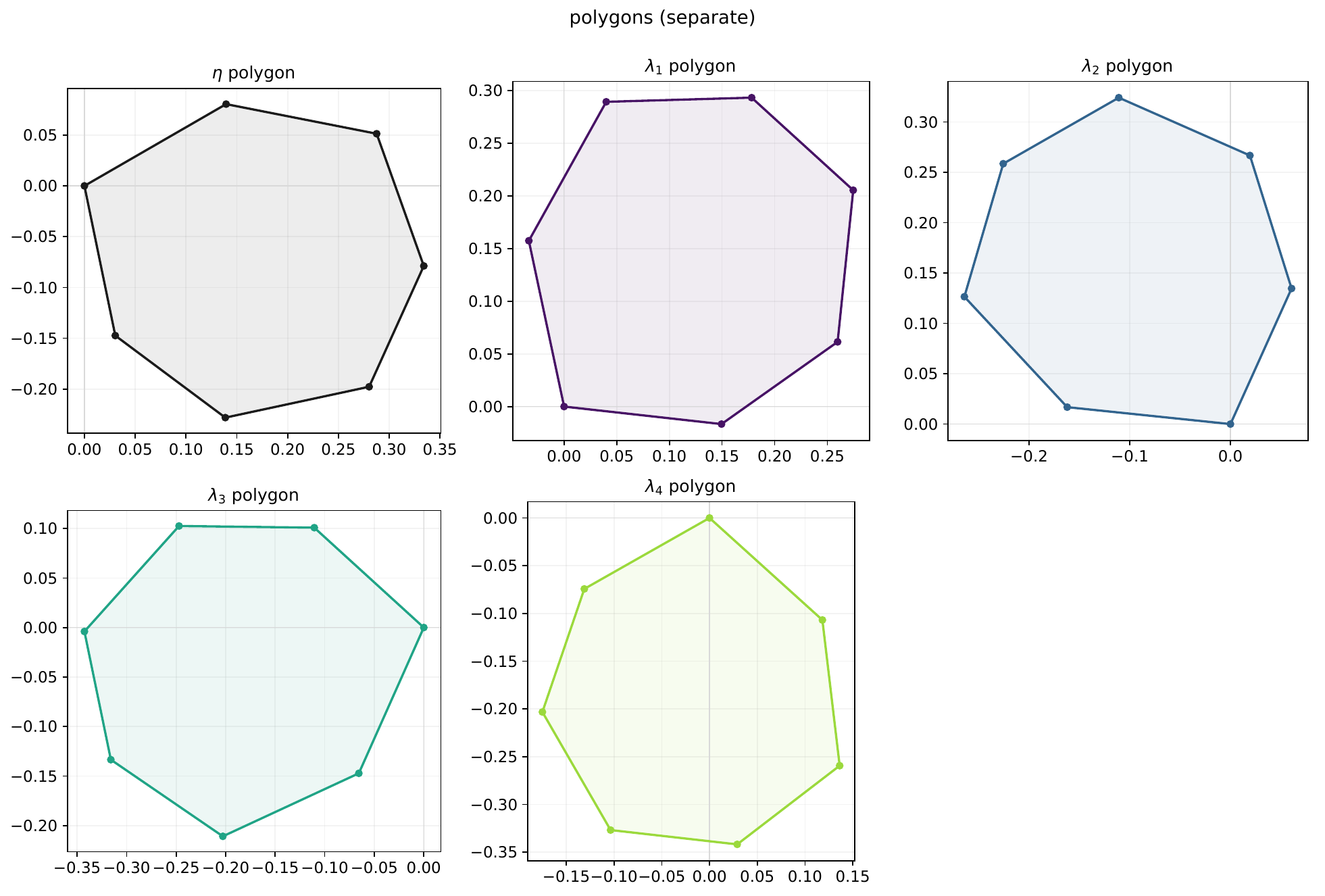}
        \caption{Set of non-symmetric image polygons with accidentally similar $\lambda_1$ polygon}
        \label{fig:non-symmetric dangerous polygon set}
    \end{subfigure}
    
    \vspace{1em}
    
    \begin{subfigure}[t]{0.9\textwidth}
        \centering
        \includegraphics[width=\textwidth,height=0.4\textheight,keepaspectratio]{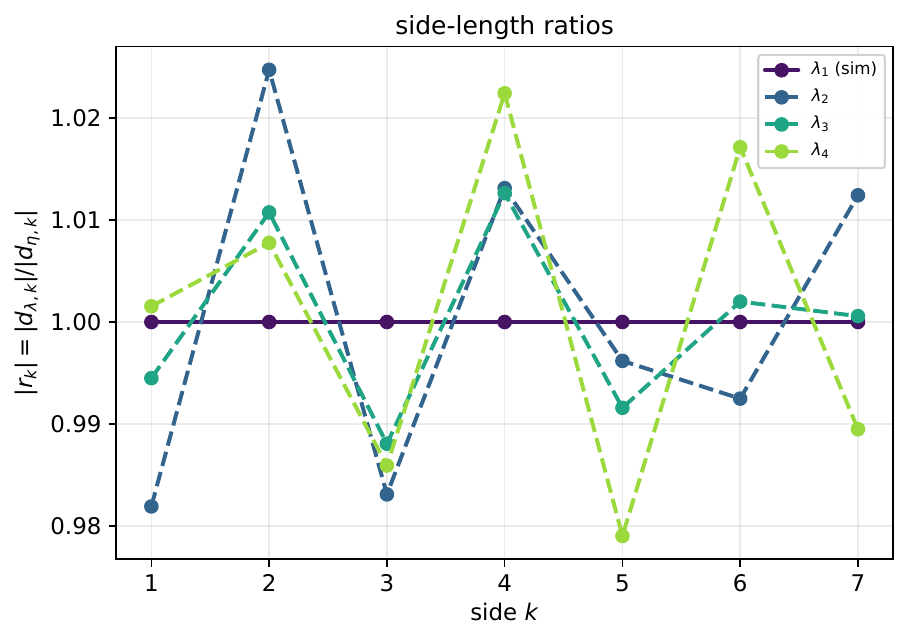}
        \caption{Ratio of lengths of side vectors of the eta polygon with each competing polygon}
        \label{fig:non-symmetric dangerous polygon side ratios}
    \end{subfigure}
    \caption{Pictured is a set of competing image polygons with no symmetric structure. Although there is no M\"{o}bius symmetry to impose structure, we still obtain an accidentally congruent competitor, but the rotation factor prevents the failure of uniqueness in this example.}
    \label{fig:non-symmetric-dangerous-polygons}
\end{figure} 

Fix a non‑M\"{o}bius branch map $\sigma=\sigma^j \notin \Gamma_B$. The side vectors
\[
d_{\eta_k}=-i\tau\,\frac{\prod_{j=1}^{n}(1-\overline{p_j}\eta_k)
\prod_{m=1}^{n+2}\eta_m}{\prod_{m\neq k}(\eta_m-\eta_k)} ,
\]
define a real‑analytic, semi‑algebraic map $\Phi:\mathcal{C}\to\mathbb{C}^{n+2}$, where
$\mathcal{C}\subset\mathbb{T}^{n+2}$ is the open semi‑algebraic set of cyclically
ordered $(n+2)$-tuples of distinct points. The condition that the competitor
built via $\sigma$ maps onto the same polygon is the existence of a shift $s$
and a complex scalar $\lambda$ such that
\[\label{eqn:semi-algebraic shift}
\Phi_k(\sigma(\eta)) = \lambda\,\Phi_{k+s}(\eta) \qquad(k=1,\dots,n+2). \tag{2}
\]
For fixed $s$ and $\lambda$ the set of $\eta$ satisfying (\ref{eqn:semi-algebraic shift}) is a semi‑algebraic subset of $\mathcal{C}$. Let $\mathcal{Z}_\sigma$ be the union
over all $s$ and all $\lambda\in\mathbb{C}^\times$ of those semi‑algebraic sets; it is
again semi‑algebraic.

If $\mathcal{Z}_\sigma$ had non‑empty interior, the ratio
$\Phi_k(\sigma(\eta))/\Phi_{k+s}(\eta)$ would be constant on an open set,
contradicting Theorem \ref{thm:cross ratio}, which states that for a non‑M\"{o}bius
branch map such a ratio can never be identically constant on any open subset of
$\mathcal{C}$. Hence $\mathcal{Z}_\sigma$ is a proper semi‑algebraic subset of
$\mathcal{C}$ with its dimension strictly less than $\dim\mathcal{C}=n+2$.
From $v_{k+1}=v_k+d_k$ with a fixed $v_1$, we have a surjective linear map $\Psi:\mathbb{C}^{n+2}\to\mathcal{P}$.

The image $\Psi(\Phi(\mathcal{Z}_\sigma))$ is a semi‑algebraic subset of
$\mathcal{P}$ of dimension less than $\dim\mathcal{P}=2n+4$, hence a proper
semi‑algebraic set. Let $\mathcal{E}_\sigma$ be its closure in the Zariski
topology intersected with $\mathcal{P}$, which is also a proper semi‑algebraic subset.
Define
\[
\mathcal{E}_{\mathrm{non-sym}} = \bigcup_{\sigma\notin\Gamma_B} \mathcal{E}_\sigma
\]
and 
\[
\mathcal{E} = \mathcal{E}_{\mathrm{sym}} \cup \mathcal{E}_{\mathrm{non-sym}}
\cup \{\text{degenerate polygons}\}.
\]
All three components are proper semi‑algebraic subsets, therefore, their union
$\mathcal{E}$ is also a proper semi‑algebraic subset of $\mathcal{P}$.
Take any $\Omega_{n+2}\in\mathcal{P}\setminus\mathcal{E}$. By construction,
non‑symmetric competitors cannot map onto $\Omega_{n+2}$, and the symmetric ones can
do so only if the conditions in the theorem are violated. Hence, for such
$\Omega_{n+2}$, uniqueness holds if and only if those conditions are satisfied. 
\end{proof}

\begin{table}[htbp]
  \centering
  \caption{The $n=5$ example of a non-symmetric competitor onto a congruent polygon found by numerical search. Left: jump-point configuration $\{\eta_k\}$. Right: roots $\{p_j\}$ of the degree-5 Blaschke dilatation $B_5$. Values shown to six decimal places.}
  \label{tab:example-n5}
  \begin{tabular}[t]{c S[table-format=-1.6] S[table-format=-1.6] S[table-format=1.6]}
    \toprule
    $k$ & {$\operatorname{Re}\eta_k$} & {$\operatorname{Im}\eta_k$} & {$\theta_k = \Arg\eta_k$} \\
    \midrule
    1 &  0.997404 & -0.072011 & 6.211112 \\
    2 &  0.620457 &  0.784241 & 0.901472 \\
    3 & -0.233866 &  0.972269 & 1.806848 \\
    4 & -0.891566 &  0.452891 & 2.671588 \\
    5 & -0.876954 & -0.480573 & 3.642901 \\
    6 & -0.235940 & -0.971768 & 4.474203 \\
    7 &  0.661447 & -0.749992 & 5.435135 \\
    \bottomrule
  \end{tabular}
  \hspace{1.5em}
  \begin{tabular}[t]{c S[table-format=-1.6] S[table-format=-1.6]}
    \toprule
    $j$ & {$\operatorname{Re}p_j$} & {$\operatorname{Im}p_j$} \\
    \midrule
    1 &  0.490168 &  0.001067 \\
    2 &  0.162801 &  0.468258 \\
    3 & -0.417791 &  0.308854 \\
    4 & -0.400914 & -0.306785 \\
    5 &  0.152191 & -0.465739 \\
    \bottomrule
  \end{tabular}
\end{table}

Then, by the results of Theorem \ref{thm:nUniqueness}, we have a full characterization of when uniqueness can fail due to symmetric competitors. From Corollary \ref{cor:measure zero} and Theorem \ref{thm:semi-algebraic polygons}, we also have restrictions on the set of non-symmetric competitors. While we cannot show non-uniqueness to be impossible, we can show that non-symmetric competitors threaten uniqueness of $f$ for exceptional configurations, with the exceptional set of non-symmetric non-unique mappings being thin in both the configuration space and the space of image polygons.

We find one example of a non-symmetric competitor producing a similar polygon, albeit with a rotation that prevents a failure of uniqueness. The configuration data for this example is found in Table \ref{tab:example-n5}, and the polygons along with a graph of the ratio of each side length is found in Figure \ref{fig:non-symmetric-dangerous-polygons}. 

\subsection*{Acknowledgements}
The research was partly supported by NSF of Guangdong Province under the number 2024A1515010467, Li Ka Shing Foundation under the number 2024LKSFG06, and Huaqiao University Research Startup Fund under the number 26BS145.

\bibliographystyle{amsplain}
\bibliography{references}

@article{BHRW2026,
  author    = {Bshouty, D. and Huang, J. and Rasila, A. and Wallace, T.},
  title     = {On Uniqueness of Harmonic Mappings with {B}laschke Dilatations},
  journal   = {The Journal of Geometric Analysis},
  volume    = {36},
  number    = {105},
  year      = {2026},
  doi       = {10.1007/s12220-026-02320-4},
}

@article{ClunieSheilSmall1984,
  author  = {Clunie, J. and Sheil-Small, T.},
  title   = {Harmonic univalent functions},
  journal = {Ann. Acad. Sci. Fenn. Ser. A I Math.},
  volume  = {9},
  year    = {1984},
  pages   = {3--25},
  doi     = {10.5186/aasfm.1984.0905}
}

@article{CraigheadCarroll1995,
  author    = {Craighead, R. L. and Carroll, F. W.},
  title     = {A Decomposition of Finite {B}laschke Products},
  journal   = {Complex Variables, Theory and Application: An International Journal},
  volume    = {26},
  number    = {4},
  pages     = {333--341},
  year      = {1995},
  publisher = {Taylor \& Francis},
  doi       = {10.1080/17476939508814794},
}

@article{CassierChalendar2000,
  author    = {Cassier, G. and Chalendar, I.},
  title     = {The Group of the Invariants of a Finite {B}laschke Product},
  journal   = {Complex Variables, Theory and Application: An International Journal},
  volume    = {42},
  number    = {3},
  pages     = {193--206},
  year      = {2000},
  publisher = {OPA (Overseas Publishers Association)},
}

@article{BshoutyHengartner1997,
  author    = {Bshouty, D. and Hengartner, W.},
  title     = {Boundary Values versus Dilatations of Harmonic Mappings},
  journal   = {Journal d'Analyse Math{\'e}matique},
  volume    = {72},
  pages     = {141--164},
  year      = {1997},
}

@article{HengartnerSchober1987,
  author  = {Hengartner, W. and Schober, G.},
  title   = {Univalent harmonic functions},
  journal = {Trans. Amer. Math. Soc.},
  volume  = {299},
  number  = {1},
  year    = {1987},
  pages   = {1--31}
}

@article{SheilSmall1989,
  author  = {Sheil-Small, T.},
  title   = {On the {F}ourier series of a step function},
  journal = {Michigan Math. J.},
  volume  = {36},
  year    = {1989},
  pages   = {459--475}
}

@article{Heins1962,
  author    = {Heins, M.},
  title     = {On a class of conformal metrics},
  journal   = {Nagoya Math. J.},
  volume    = {21},
  pages     = {1--60},
  year      = {1962},
}

@article{HengartnerSchober1986,
  author  = {Hengartner, W. and Schober, G.},
  title   = {Harmonic mappings with given dilatation},
  journal = {J. London Math. Soc. (2)},
  volume  = {33},
  number  = {3},
  year    = {1986},
  pages   = {473--483}
}

@article{Weitsman2000,
  author  = {Weitsman, A.},
  title   = {On univalent harmonic mappings and minimal surfaces},
  journal = {Pacific J. Math.},
  volume  = {192},
  number  = {1},
  year    = {2000},
  pages   = {191--200}
}

@article{BshoutyLyzzaikWeitsman2007,
  author  = {Bshouty, D. and Lyzzaik, A. and Weitsman, A.},
  title   = {Uniqueness of harmonic mappings with {B}laschke dilatations},
  journal = {J. Geom. Anal.},
  volume  = {17},
  number  = {1},
  year    = {2007},
  pages   = {41--47}
}

@article{KrausRoth2008,
  author  = {Kraus, D. and Roth, O.},
  title   = {Critical points of inner functions, nonlinear partial differential equations, and an extension of {L}iouville's theorem},
  journal = {Journal of the London Mathematical Society},
  volume  = {77},
  number  = {1},
  year    = {2008},
}

@article{Nehari1947,
  author  = {Nehari, Z.},
  title   = {A generalization of {S}chwarz' lemma},
  journal = {Duke Math. J.},
  volume  = {14},
  number  = {4},
  year    = {1947},
  pages   = {1035--1049},
  doi     = {10.1215/S0012-7094-47-01479-8}
}

@book{Beardon1983,
  author    = {Beardon, A. F.},
  title     = {The Geometry of Discrete Groups},
  series    = {Graduate Texts in Mathematics},
  volume    = {91},
  publisher = {Springer-Verlag, New York},
  year      = {1983},
  doi       = {10.1007/978-1-4612-1146-4}
}
\end{document}